\documentclass[11pt]{amsart}
\usepackage[T1]{fontenc}
\usepackage{lmodern}
\usepackage{amsmath,amssymb,amsthm}
\usepackage[margin=27mm]{geometry}
\usepackage{enumitem}
\usepackage{booktabs}
\usepackage{graphicx}
\usepackage{array}
\usepackage{url}
\newtheorem{theorem}{Theorem}[section]
\newtheorem{proposition}[theorem]{Proposition}
\newtheorem{lemma}[theorem]{Lemma}
\newtheorem{corollary}[theorem]{Corollary}
\theoremstyle{definition}
\newtheorem{fact}[theorem]{Computation}
\newtheorem{remark}[theorem]{Remark}
\newtheorem{question}[theorem]{Question}
\newcommand{\lk}{\operatorname{lk}}
\newcommand{\PP}{\mathcal P}
\newcommand{\KK}{\mathcal K}
\newcommand{\FF}{\mathbb F_2}
\newcommand{\Gop}{G_{\mathrm{op}}}
\newcommand{\Gad}{G_{\mathrm{ad}}}
\begin{document}
\title{Forbidden minors for primitive and knotless graphs}
\author{Makoto Ozawa}
\address{Department of Natural Sciences, Faculty of Arts and Sciences, Komazawa University, Tokyo 154-8525, Japan}
\subjclass[2020]{Primary 57M15, Secondary 57K10, 05C83}
\keywords{Spatial graph, primitive embedding, knotless embedding, forbidden minor, linking number}
\begin{abstract}
A graph is primitive if it embeds in $S^3$ so that contracting any spanning tree of any component gives a trivial bouquet. Every primitive graph is knotless, but not conversely, in contrast to the equivalence of flat and linkless embeddability due to Robertson, Seymour and Thomas. We compare the forbidden minors for the two classes. Although one class contains the other, neither set of forbidden minors contains the other. The two sets coincide up to size $22$. Foisy's graph is a forbidden minor only for knotless graphs, and we find $20$ graphs of size $28$ which are forbidden minors only for primitive graphs. Five of these are exactly the forbidden minors for primitive graphs among the minors of Foisy's graph, and the other $15$ are their cousins under $\Delta Y$- and $Y\Delta$-exchanges. We also show that the class of primitive graphs is closed under $1$-sums and $2$-sums, so that its forbidden minors are $3$-connected, and that it has at least $1473$ forbidden minors, including all $1344$ minor-minimal intrinsically knotted graphs in the family of the complement of $C_7\sqcup K_2$. The proofs of non-primitivity combine linking numbers with Nikkuni's handcuff invariant. They are given by hand for two graphs, and the classifications are computer-assisted.
\end{abstract}
\maketitle

\section{Introduction}

An embedding of a graph in $S^3$ is \emph{linkless} if it contains no nontrivial link consisting of disjoint cycles, and \emph{flat} if every cycle bounds a disk whose interior is disjoint from the graph. Robertson, Seymour and Thomas \cite{RST} proved that an embedding is flat if and only if its restriction to every subgraph is free, and that a graph has a flat embedding if and only if it has a linkless embedding. Thus the two classes of graphs have the same forbidden minors, namely the seven graphs of the Petersen family.

This raised the question whether knotless embeddings admit a similar description. An embedding of a graph $G$ is \emph{knotless} if every cycle is unknotted. It is \emph{primitive} if for each component $G_i$ and each spanning tree $T_i$ of $G_i$ the bouquet $G_i/T_i$ is trivial. Primitive embeddings were introduced by Tsutsumi and the author \cite{OT} as the counterpart of flat embeddings: an embedding is primitive if and only if its restriction to every connected subgraph is free \cite[Theorem 1.1]{OT}. Every primitive embedding is knotless, and it was conjectured that a graph has a primitive embedding if and only if it has a knotless embedding \cite[Conjecture 1.2]{OT}. The conjecture is false. The graph obtained from Foisy's graph $F$ by deleting an edge of its central hexagon is knotless but not primitive \cite{Oz}.

In this paper we study what remains of the analogy on the level of forbidden minors. Let $\PP\subset\KK$ be the classes of graphs with a primitive, respectively knotless, embedding. Both are closed under minors. For a minor-closed class $\mathcal C$ let $\Omega(\mathcal C)$ be the finite set of minor-minimal graphs outside $\mathcal C$. For $\KK$ a list of $3028$ graphs is given in \cite{MMIK}, where the minimality of some of them depends on a positive answer to a question of Foisy. If \cite[Conjecture 1.2]{OT} were true, then $\Omega(\PP)$ and $\Omega(\KK)$ would be equal, as they are for flat and linkless embeddings. In fact neither contains the other. The inclusion of the classes gives no inclusion of the sets of forbidden minors, but it relates them as follows.

\begin{proposition}\label{compare}
\begin{enumerate}[label=(\roman*)]
\item Every graph in $\Omega(\KK)$ has a minor in $\Omega(\PP)$.
\item $\Omega(\PP)\setminus\Omega(\KK)$ consists of the knotless graphs in $\Omega(\PP)$. It is nonempty because $\PP\neq\KK$.
\item $\Omega(\KK)\setminus\Omega(\PP)$ consists of the graphs in $\Omega(\KK)$ which have a proper minor that is knotless but not primitive.
\end{enumerate}
\end{proposition}

\begin{proof}
(i) A graph in $\Omega(\KK)$ is not knotless, hence not primitive.

(ii) A graph in $\Omega(\KK)$ is not knotless. Conversely, let $G\in\Omega(\PP)$ be not knotless. Its proper minors are primitive, hence knotless, so $G\in\Omega(\KK)$. If $G\in\KK\setminus\PP$, then $G$ has a minor in $\Omega(\PP)$, and this minor is knotless.

(iii) Let $G\in\Omega(\KK)$. Then $G$ is not primitive and its proper minors are knotless. So $G\notin\Omega(\PP)$ if and only if some proper minor of $G$ is not primitive.
\end{proof}

\begin{corollary}\label{noinclusion}
Neither of the sets $\Omega(\KK)$ and $\Omega(\PP)$ contains the other.
\end{corollary}

\begin{proof}
By (ii), $\Omega(\PP)\not\subset\Omega(\KK)$. Foisy's graph $F$ lies in $\Omega(\KK)$ \cite{Fo} and has a proper minor that is knotless but not primitive \cite{Oz}, so $F\notin\Omega(\PP)$ by (iii).
\end{proof}

The theorems below make this comparison explicit. A \emph{$1$-sum} identifies a vertex of one graph with a vertex of another. A \emph{$2$-sum} identifies an edge of one graph with an edge of another, neither being a loop, and the resulting edge is then either kept or deleted.

\begin{theorem}\label{conn}
The class $\PP$ is closed under disjoint unions, $1$-sums and $2$-sums. Consequently every graph in $\Omega(\PP)$ is $3$-connected.
\end{theorem}

\begin{theorem}\label{small}
Up to size $22$ the sets $\Omega(\PP)$ and $\Omega(\KK)$ coincide: they contain $14$ graphs of size $21$ and $92$ of size $22$. All three members of $\Omega(\KK)$ of size $23$ also lie in $\Omega(\PP)$.
\end{theorem}

To state the main result we recall Foisy's graph $F$. Write $X,U,V,Y$ for the triples of vertices labelled $a,b,c,d$. Then $F$ consists of $L=K_{3,3}(X,U)$, $R=K_{3,3}(Y,V)$, a vertex $z$ joined to $X\cup Y$, and the hexagon $b_3c_3b_2c_2b_1c_1$. Put
\[
\Gop=F-\{b_3c_1,\;b_2c_2\},\qquad \Gad=F-\{b_3c_1,\;b_1c_1\},
\]
so that two opposite, respectively two adjacent, edges of the hexagon are deleted. The left part $K_{3,4}(X,U\cup z)$ of $F$ is attached to the rest along the four terminals $z,b_1,b_2,b_3$. For a path $\pi$ of length two on these terminals let $F_\pi$ be obtained from $F$ by replacing this left part with $K_{2,4}(\{a_2,a_3\},\{z,b_1,b_2,b_3\})\cup\pi$. The $12$ paths give three graphs up to isomorphism, represented by
\[
\pi=b_2zb_3,\qquad \pi=b_3b_2z,\qquad \pi=b_2b_1b_3 .
\]
Each $F_\pi$ is a minor of $F$: contract an edge joining $a_1$ to the middle vertex of $\pi$, which gives three edges at that vertex, and delete one of them.

\begin{theorem}\label{main}
The graphs in $\Omega(\PP)$ that are minors of $F$ are exactly the five graphs $\Gop$, $\Gad$, $F_{b_2zb_3}$, $F_{b_3b_2z}$ and $F_{b_2b_1b_3}$. They are knotless.
\end{theorem}

\begin{figure}[ht]
\centering
\includegraphics[width=\textwidth]{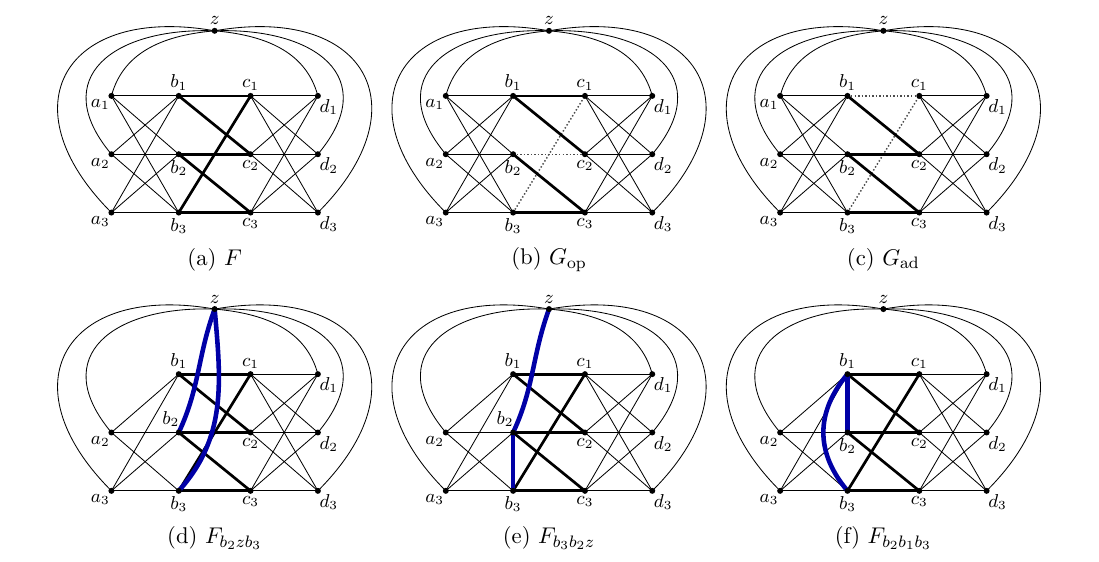}
\caption{Foisy's graph $F$ and the five forbidden minors of Theorem~\ref{main}. Thick black edges belong to the central hexagon, and dotted edges are deleted. In (d)--(f) the vertex $a_1$ is removed and the thick blue path $\pi$ of length two is added on the terminals $z,b_1,b_2,b_3$. Only marked points are vertices.}
\label{fig:graphs}
\end{figure}

The graphs are shown in Figure~\ref{fig:graphs}.

\begin{center}
\begin{tabular}{lccl}
\toprule
graph & order & size & degrees\\
\midrule
$\Gop$ & 13 & 28 & $4^{10}\,5^{2}\,6$\\
$\Gad$ & 13 & 28 & $3\,4^{8}\,5^{3}\,6$\\
$F_{b_2zb_3}$ & 12 & 28 & $4^{6}\,5^{5}\,7$\\
$F_{b_3b_2z}$ & 12 & 28 & $4^{6}\,5^{4}\,6^{2}$\\
$F_{b_2b_1b_3}$ & 12 & 28 & $4^{5}\,5^{6}\,6$\\
\bottomrule
\end{tabular}
\end{center}

\begin{corollary}\label{contr}
For every edge $e$ of $F$ the graph $F-e$ is not primitive. The graph $F/e$ is primitive if and only if it is 2-apex, and this holds precisely when $e$ is an edge of the hexagon. In particular $F-b_3c_1\notin\Omega(\PP)$.
\end{corollary}

\begin{proof}
By Computation~\ref{lattice}(b), the graphs $F-e$, and $F/e$ for $e$ not in the hexagon, properly contain one of the five graphs. So they are not primitive, not 2-apex, and not in $\Omega(\PP)$. The symmetries of $F$ act transitively on the edges of the hexagon, so for the converse let $e=b_3c_1$, and let $w$ be the contracted vertex. Deleting $w$ and $z$ leaves two copies of $K_{3,2}$, with parts $X,\{b_1,b_2\}$ and $Y,\{c_2,c_3\}$, joined by the edges $b_1c_2,\ b_2c_2,\ b_2c_3$. Draw the copies in disjoint disks, one beside the other, with $b_1,b_2$ and $c_2,c_3$ on the facing boundary arcs, each in this order from top to bottom. Then the three edges can be drawn without crossings. So $F/e$ is 2-apex, hence primitive \cite[Theorem 1.9]{OT}.
\end{proof}

Two graphs are \emph{cousins} if they are related by a sequence of $\Delta Y$- and $Y\Delta$-exchanges.

\begin{theorem}\label{cousins}
Together with their cousins the five graphs of Theorem~\ref{main} form three families, namely $\{\Gop\}$, a family of $9$ graphs containing $\Gad$, and a family of $10$ graphs containing the three graphs $F_\pi$. All $20$ graphs lie in $\Omega(\PP)\setminus\Omega(\KK)$.
\end{theorem}

\begin{theorem}\label{count}
Let $G_{9,28}$ be the complement of the disjoint union of a $7$-cycle and an edge. Of its $1609$ cousins exactly $1344$ lie in $\Omega(\KK)$, and all of these lie in $\Omega(\PP)$. In particular $|\Omega(\PP)|\geq1473$.
\end{theorem}

\begin{figure}[ht]
\centering
\includegraphics[width=.95\textwidth]{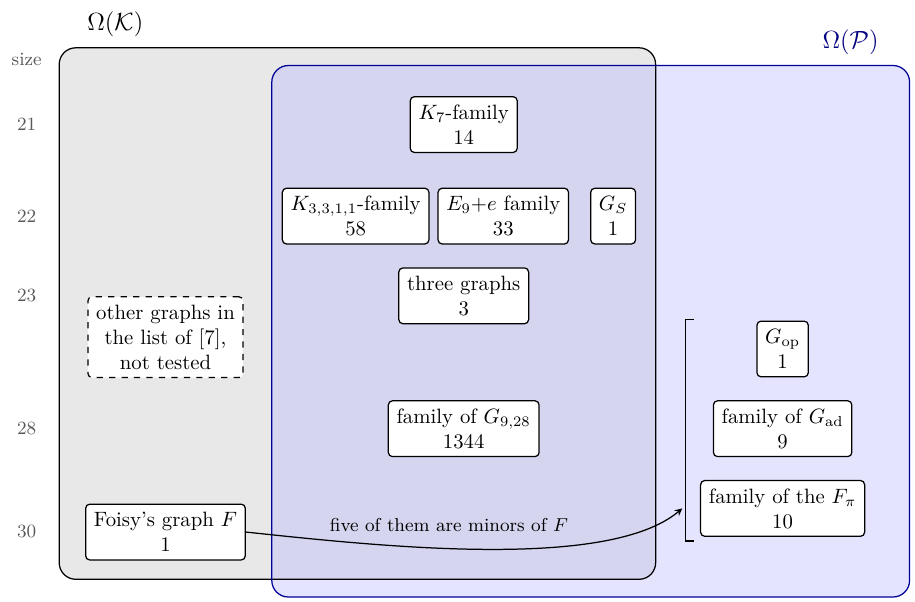}
\caption{An overview of $\Omega(\KK)$ and $\Omega(\PP)$, arranged by size. The numbers count graphs in $\Omega(\KK)$ or $\Omega(\PP)$. Those up to size $23$ for $\Omega(\KK)$ are taken from \cite{KM}, the others are from this paper. The three families on the right have size $28$. Both sets may have further members.}
\label{fig:map}
\end{figure}

Figure~\ref{fig:map} gives an overview of the known members of $\Omega(\KK)$ and $\Omega(\PP)$ and illustrates Proposition~\ref{compare}: the graphs on the right are knotless, and Foisy's graph on the left contains five of them as minors. The families are discussed in Section~\ref{sec:fam}.

\begin{corollary}
Primitivity and the condition $\mu(G)\le5$ on Colin de Verdi\`ere's invariant are independent.
\end{corollary}

\begin{proof}
The graph $N_9$ obtained from the $K_7$-family by $Y\Delta$-exchanges is primitive (Computation~\ref{c2}), and $\mu(N_9)=\mu(K_7)=6$ since $\mu$ is preserved by $\Delta Y$- and $Y\Delta$-exchanges when it is at least $4$. Conversely $\Gop\notin\PP$, while $\mu(\Gop)\le\mu(F)=5$ \cite{MNPP}.
\end{proof}

Theorem~\ref{conn} is proved in Section~\ref{sec:conn}. Sections~\ref{sec:lk}--\ref{sec:ad} prove by hand that $\Gop$ and $\Gad$ are not primitive. Section~\ref{sec:mod2} gives a finite test which certifies non-primitivity, Section~\ref{sec:comp} contains the computations for Theorems~\ref{small} and \ref{main}, and Section~\ref{sec:fam} those for Theorems~\ref{cousins} and \ref{count}. In Section~\ref{sec:hier} we compare the results with those for outerplanar, planar and linkless graphs (Table~\ref{tab:hier}).

\section{Connectivity}\label{sec:conn}

\begin{proposition}\label{sum}
\begin{enumerate}[label=(\roman*)]
\item Let $G=G_1\cup G_2$, where $G_1\cap G_2$ is empty or a vertex. Then $G$ is primitive if and only if $G_1$ and $G_2$ are primitive.
\item Let $G=G_1\cup G_2$ with $G_1\cap G_2=\{u,v\}$, $u\ne v$, and let $G_k^+=G_k\cup e$ with a new edge $e=uv$. If $G_1^+$ and $G_2^+$ are primitive, then so are $G\cup e$ and $G$. Conversely, if $G\cup e$ is primitive, or if $G$ is primitive and both $G_1$ and $G_2$ contain a path from $u$ to $v$, then $G_1^+$ and $G_2^+$ are primitive.
\end{enumerate}
\end{proposition}

\begin{figure}[ht]
\centering
\includegraphics[width=\textwidth]{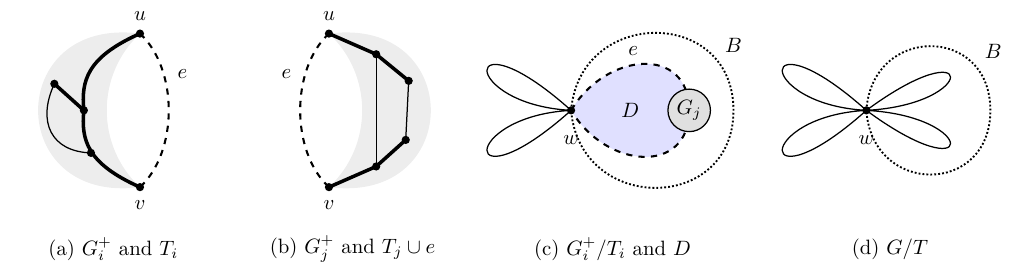}
\caption{The proof of Proposition~\ref{sum}(ii). (a), (b) The two sides, with $T_i$ and $T_j$ thick and the edge $e$ dashed. The tree $T$ joins $u$ to $v$ on the side of $G_i$. (c) After contracting $T_i$ the loop $e$ bounds a disk $D$, and $G_j$ lies in a small ball on $e$. (d) Contracting the rest of $e$ and $T_j$ gives a one-point union separated by $\partial B$.}
\label{fig:gluing}
\end{figure}

\begin{proof}
The converse directions hold because $\PP$ is closed under minors: $G_k^+$ is a subgraph of $G\cup e$, and it is a minor of $G$ if the other side contains a path from $u$ to $v$.

(i) If $G_1\cap G_2=\emptyset$, place primitive embeddings of $G_1$ and $G_2$ in disjoint balls. If $G_1\cap G_2$ is a vertex, place them on the two sides of a sphere through this vertex. Contracting a spanning tree of the component containing the vertex gives the one-point union of two trivial bouquets, separated by the sphere, which is trivial.

(ii) By (i) we may assume that $G_1^+$ and $G_2^+$ are connected. Since $G$ is a subgraph of $G\cup e$, it suffices to consider $G\cup e$. We add the edge $e$ of $G\cup e$ to $G_1$. This replaces $G_1^+$ by the graph with $e$ doubled, which is still primitive by \cite[Lemma 2.5]{OT}. Thus it suffices to show that $G$ is primitive when $G_1^+$ and $G_2^+$ are primitive and $G_1$ contains a path from $u$ to $v$. In particular $G$ is connected.

Remove a thin ball around $e$, meeting $G_k^+$ in $e$, from each copy of $S^3$, and glue the two complementary balls along their boundary spheres, matching $u$ and $v$. This embeds $G$. Let $T$ be a spanning tree of $G$ and $T_k=T\cap G_k$. The path in $T$ from $u$ to $v$ lies in exactly one of $G_1,G_2$, say in $G_i$, and we let $j\neq i$. Then $T_i$ is a spanning tree of $G_i^+$ not containing $e$, and $T_j\cup e$ is a spanning tree of $G_j^+$; see Figure~\ref{fig:gluing}(a), (b).

Since $G_i^+$ is primitively embedded, $G_i^+/T_i$ is a trivial bouquet. Let $w$ be its vertex. The edge $e$ is one of its loops, so $e$ bounds a disk $D$ whose interior is disjoint from the bouquet. Hence there is a ball $B\supset D$ which meets the bouquet exactly in $e$, with $w\in\partial B$. The embedded graph $G/T$ is obtained from $G_i^+/T_i$ as follows: replace a subarc of $e$, in a small ball inside $B$, by $G_j$, and then contract the rest of $e$ and $T_j$; see Figure~\ref{fig:gluing}(c), (d). All this takes place in $B$. Therefore $G/T$ is the one-point union at $w$, separated by the sphere $\partial B$, of two bouquets. One is $G_i^+/T_i$ without the loop $e$, which is trivial. Since $e$ is unknotted in $B$, the other is $G_j^+/(T_j\cup e)$, which is trivial because $G_j^+$ is primitively embedded. So $G/T$ is trivial. As $T$ was arbitrary, the embedding of $G$ is primitive.
\end{proof}

\begin{proof}[Proof of Theorem~\ref{conn}]
The first statement is Proposition~\ref{sum}. Let $G\in\Omega(\PP)$. By \cite[Lemmas 2.3--2.5]{OT}, $G$ is simple with minimum degree at least $3$. If $G$ is not $2$-connected, then by Proposition~\ref{sum}(i) a proper subgraph of $G$ is not primitive, a contradiction. Suppose that $G$ is $2$-connected and $G=G_1\cup G_2$ with $G_1\cap G_2=\{u,v\}$, where each $G_k$ has a further vertex. An edge $uv$, if present, is put in $G_1$. Each $G_k$ contains a path from $u$ to $v$, so $G_k^+$ is, up to a parallel edge, a proper minor of $G$, and hence primitive. By Proposition~\ref{sum}(ii), $G$ is primitive, a contradiction.
\end{proof}

By Tutte's decomposition into $3$-connected components, Proposition~\ref{sum} also gives the following.

\begin{corollary}
A graph is primitive if and only if all its $3$-connected components are primitive.
\end{corollary}

\begin{remark}\label{threesum}
The class $\PP$ is not closed under $3$-sums, that is, under identifying triangles. The graph $N_9$ of Computation~\ref{c2}(a) is primitive, and it has a triangle on which a $\Delta Y$-exchange gives a member of the $K_7$-family. This member is a subgraph of the $3$-sum of $N_9$ and $K_4$ along that triangle, so the $3$-sum is intrinsically knotted, although $K_4$ is primitive. The triangle therefore bounds no disk with interior disjoint from the graph in any primitive embedding of $N_9$, by \cite[Theorem 1.5]{OT}.
\end{remark}

\section{Linking lemmas}\label{sec:lk}

We keep the notation of \cite{Oz}. Fix a knotless embedding of $G\in\{\Gop,\Gad\}$. Put $A_{\alpha i}=L-\{a_\alpha,b_i\}$, $B_{\beta j}=R-\{d_\beta,c_j\}$, $L^+=K_{3,4}(X,U\cup z)$, $R^+=K_{3,4}(Y,V\cup z)$. A pair of disjoint cycles is \emph{active} if its linking number is nonzero. By \cite[Lemma 2]{Oz}, a knotless $K_{4,4}$ has exactly two active pairs, they are complementary, have $|\lk|=1$, and are unchanged when one edge is re-embedded keeping knotlessness. A knotless $K_{4,4}$ minus an edge has exactly one active pair, with $|\lk|=1$ \cite{OD}.

In both graphs every $b_i$ has a neighbour in $V$. This is all that the following lemma needs.

\begin{lemma}\label{left}
\begin{enumerate}[label=(\roman*)]
\item Every cycle of $L$ has linking number $0$ with every cycle of $R^+$.
\item There is a unique $(\alpha,i)$ with $|\lk(A_{\alpha i},\,z a_\alpha b_i c_k d_q z)|=1$ for every edge $b_ic_k$ and every $q$.
\item Write $\{\alpha,r,s\}=\{i,m,n\}=\{1,2,3\}$ and $Q=z a_r b_i a_s z$. For all edges $b_mc_k,\,b_nc_l$ and every $q$, $|\lk(Q,W)|=1$, where $W=a_\alpha b_m c_k d_q c_l b_n a_\alpha$ if $k\ne l$ and $W=a_\alpha b_m c_k b_n a_\alpha$ if $k=l$.
\end{enumerate}
\end{lemma}

\begin{proof}
Choose an edge $b_ic_{k(i)}$ for each $i$. Contracting the star at $d_q$ with leaves $c_1,c_2,c_3$ to $w$, with $wz=d_qz$, gives $K_{4,4}$ with parts $X\cup w$, $U\cup z$. The proof of \cite[Lemma 3]{Oz} applies with $c_{k(i)}$ in place of $c_i$: for $D=z d_p c_\ell d_q z$ contract the star at $d_p$ together with $c_\ell d_q$, and compare the two choices $d_pz$, $d_qz$ for $wz$. They agree off $wz$, so the same pair $(A_{\alpha i},\cdot)$ is active for both, while the lifts of the second cycle differ by $\pm D$. Hence $\lk(A_{\alpha i},D)\neq0$ for at most one index pair, and the relation $\sum_i\pm A_{\alpha i}=0$ in the theta graph $L-a_\alpha$ excludes a single nonzero value. Squares $D$ generate the cycles of $R^+$ and the $A_{\alpha i}$ those of $L$. This is (i).

Exactly one active pair of the minor uses $wz$. It lifts to $(A_{\alpha i},z a_\alpha b_i c_{k(i)}d_qz)$. Changing an attachment $k(\cdot)$ changes one edge at $w$, so the active pairs persist. Changing $q$ changes the lift by a cycle of $R^+$, so (i) applies. This is (ii). The complementary pair is also active in every one of these minors, and it lifts to $(Q,W)$. This is (iii).
\end{proof}

\begin{lemma}\label{end}
Suppose that every knotless embedding of $G$ contains cycles $C_1,\dots,C_4$ such that $C_i\cap C_{i+1}$ is a nonempty path (possibly a vertex), nonsuccessive cycles are disjoint, $\lk(C_1,C_4)=0$, and $\lk(C_1,C_3)\lk(C_2,C_4)\neq0$. If $G$ is $3$-connected, then $G$ has no primitive embedding.
\end{lemma}

\begin{proof}
This is the final argument of \cite{Oz}. By Menger's theorem there are three disjoint paths from $C_1$ to $C_4$ whose interiors avoid both cycles. Together with the cycles they form a subdivision of the graph $H_3$ of \cite{OT}, two disjoint cycles joined by three disjoint edges. By \cite[Theorem 1.12(iii)]{OT}, in a primitive embedding $C_1\cup C_4$ is a $(2,2m)$-torus link with $|m|=|\lk(C_1,C_4)|=0$, so it is the unlink. Contract the three intersection paths. Each meets at most one member of each nonsuccessive pair, so the link types are preserved. The result is a primitive embedding of a subdivision of $P_4$, contradicting \cite[Lemma 5]{Oz}. That lemma is based on Nikkuni's invariant of handcuff graphs \cite{Ni} and needs only that the two opposite linking numbers are nonzero.
\end{proof}

Both $\Gop$ and $\Gad$ are $3$-connected because deleting at most two vertices leaves each $K_{3,3}$ connected, and a central edge or $z$ joins them.

\section{Opposite edges: $\Gop$}\label{sec:op}

The central edges are $b_1c_1,\ b_1c_2,\ b_2c_3,\ b_3c_3$. The involution $a_i\leftrightarrow d_i$, $b_i\leftrightarrow c_{4-i}$ preserves $\Gop$, and so does the exchange $b_2\leftrightarrow b_3$. Hence Lemma~\ref{left} also holds with the sides reversed: every cycle of $R$ has linking number $0$ with every cycle of $L^+$, and there is $(\beta,j)$ with
\begin{equation}\label{right}
|\lk(B_{\beta j},\,z d_\beta c_j b_\ell a_p z)|=1\quad\text{for every edge } b_\ell c_j\text{ and every }p .
\end{equation}

\emph{Case A: $(i,j)=(1,3)$, or $i\in\{2,3\}$ and $j\in\{1,2\}$.} There are edges $b_ic_k$, $b_\ell c_j$ with $k\ne j$, $\ell\ne i$. For $p\neq\alpha$, $q\ne\beta$ take
\[C_1=A_{\alpha i},\quad C_2=z d_\beta c_jb_\ell a_pz,\quad C_3=z a_\alpha b_ic_kd_qz,\quad C_4=B_{\beta j}.\]
The successive intersections are $b_\ell a_p$, $z$, $c_kd_q$.

\emph{Case B: $i\in\{2,3\}$, $j=3$.} By symmetry let $i=3$. With $Q=z a_rb_3a_sz$ and $q\neq\beta$ take
\[C_1=Q,\quad C_2=z d_\beta c_3b_2a_rz,\quad C_3=a_\alpha b_1c_1d_qc_3b_2a_\alpha,\quad C_4=B_{\beta3}.\]
The successive intersections are $za_r$, $b_2c_3$ and $c_1d_q$. We have $\lk(C_1,C_4)=0$ by the reversed form of (i). Moreover $|\lk(C_1,C_3)|=1$ by (iii) and $|\lk(C_2,C_4)|=1$ by \eqref{right}.

\emph{Case C: $i=1$, $j\in\{1,2\}$.} This is the image of Case B under the involution.

In Case A the linking numbers follow from (i), (ii) and \eqref{right}. Lemma~\ref{end} shows $\Gop\notin\PP$. \qed

\section{Adjacent edges: $\Gad$}\label{sec:ad}

The central edges are $b_3c_3,\ b_2c_3,\ b_2c_2,\ b_1c_2$, and $c_1$ is adjacent only to $d_1,d_2,d_3$. The reflection $b_1\leftrightarrow b_3$, $c_2\leftrightarrow c_3$ is an automorphism.

For $p\in\{1,2,3\}$ and edges $b_sc_2$, $b_tc_3$, contract the star at $a_p$ with leaves $b_1,b_2,b_3$ to $w$ and keep $R^+$, $wz=a_pz$, $wc_2=b_sc_2$, $wc_3=b_tc_3$. This minor $M_{st}^p$ is $K_{4,4}-wc_1$, so it has a unique active pair, which is of one of two types:
\begin{itemize}
\item[(I)] $(B_{\beta j},\ z d_\beta c_j b\, a_pz)$, with $j=2,b=b_s$ or $j=3,b=b_t$;
\item[(II)] $(z d_qc_1d_{q'}z,\ d_\beta c_2\cdots c_3d_\beta)$, $\{\beta,q,q'\}=\{1,2,3\}$, where $c_2\cdots c_3$ is $c_2b_sa_pb_tc_3$ for $s\neq t$.
\end{itemize}
Let $(\alpha,i)$ be as in Lemma~\ref{left}, and $\{\alpha,r,s'\}=\{1,2,3\}$. Always take $p\neq\alpha$ and $q\neq\beta$.

\emph{Case 1: $M^p_{13}$ has type II for some $p\ne\alpha$.} For any edge $b_ic_k$ take
\[C_1=A_{\alpha i},\quad C_2=c_2b_1a_pb_3c_3d_\beta c_2,\quad C_3=z a_\alpha b_ic_kd_qz,\quad C_4=z d_qc_1d_{q'}z.\]
Then $C_1\cap C_2$ is $b_1a_pb_3$, $a_pb_3$, $b_1a_p$ for $i=2,1,3$. Also $C_2\cap C_3$ is $c_k$, $b_1c_2$, $b_3c_3$ respectively, and $C_3\cap C_4=zd_q$. Moreover $\lk(C_1,C_4)=0$ by (i).

\emph{Case 2: $M^p_{13}$ has type I with index $(\beta,j)$ for some $p\neq\alpha$, and $(i,j)\ne(1,2),(3,3)$.} Put $\ell=1$ if $j=2$ and $\ell=3$ if $j=3$. Then $\ell\neq i$ and there is an edge $b_ic_k$ with $k\neq j$. Take
\[C_1=A_{\alpha i},\quad C_2=z d_\beta c_jb_\ell a_pz,\quad C_3=z a_\alpha b_ic_kd_qz,\quad C_4=B_{\beta j}.\]

\begin{figure}[ht]
\centering
\includegraphics[width=\textwidth]{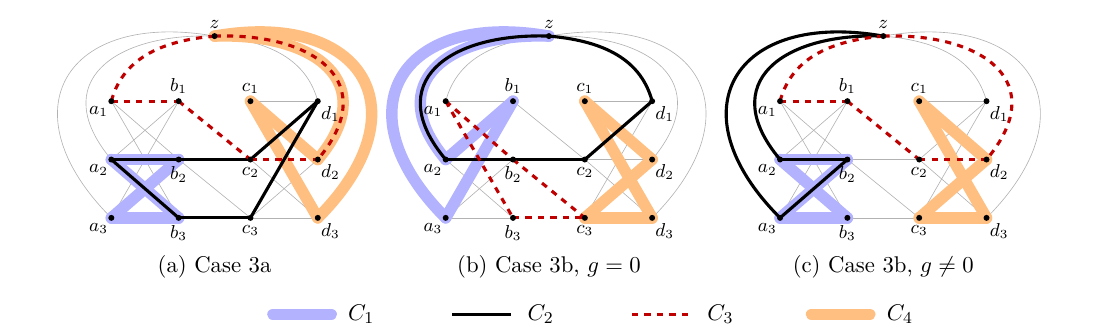}
\caption{The four cycles in Case 3 for $\Gad$, drawn for $(\alpha,r,s')=(1,2,3)$, $p=r$ and $(\beta,q,q')=(1,2,3)$. The wide bands are $C_1$ and $C_4$. Successive cycles meet in a path or a vertex, and nonsuccessive cycles are disjoint. The figures show the abstract graph.}
\label{fig:case3}
\end{figure}

\emph{Case 3: the rest.} By the reflection we may assume $i=1$, and that $M^p_{13}$ has type I with $j=2$ for both $p\neq\alpha$. Fix $p=r$ and pass to $M^p_{23}$. Only the edge $wc_2$ has changed, so the pairs of type I with $j=3$, which avoid $wc_2$, remain inactive. The cycles chosen below are shown in Figure~\ref{fig:case3}.

\emph{Case 3a: $M_{23}^p$ has type II.} Take $C_1=A_{\alpha1}$, $C_2=c_2b_2a_pb_3c_3d_\beta c_2$, $C_3=z a_\alpha b_1c_2d_qz$, $C_4=z d_qc_1d_{q'}z$. The intersections are $b_2a_pb_3$, $c_2$, $zd_q$.

\emph{Case 3b: $M^p_{23}$ has type I.} Then $j=2$, and for some $\beta$ we have $|\lk(B_{\beta2},\,z d_\beta c_2b_2a_pz)|=1$. Let $Q=z a_rb_1a_{s'}z$ and $g=\lk(B_{\beta2},Q)$.

If $g=0$, take
\[C_1=Q,\quad C_2=z d_\beta c_2b_2a_pz,\quad C_3=a_\alpha b_2c_3b_3a_\alpha,\quad C_4=B_{\beta2}.\]
The intersections are $za_p$, $b_2$, $c_3$, and $|\lk(C_1,C_3)|=1$ by (iii) with $k=l=3$.

If $g\neq0$, take
\[C_1=A_{\alpha1},\quad C_2=z a_rb_2a_{s'}z,\quad C_3=z a_\alpha b_1c_2d_qz,\quad C_4=B_{\beta2}.\]
The intersections are $a_rb_2a_{s'}$, $z$ and $d_q$. The cycles $C_2$ and $Q$ differ by the cycle $a_rb_2a_{s'}b_1$ of $L$, so (i) gives $\lk(C_2,C_4)=\pm g\neq0$. Also $\lk(C_1,C_4)=0$ by (i).

In every case nonsuccessive cycles are disjoint and the remaining linking numbers are $\pm1$ by (ii) or by the choice of the active pair. Lemma~\ref{end} shows $\Gad\notin\PP$. \qed

\section{A test for non-primitivity}\label{sec:mod2}

\begin{figure}[ht]
\centering
\includegraphics{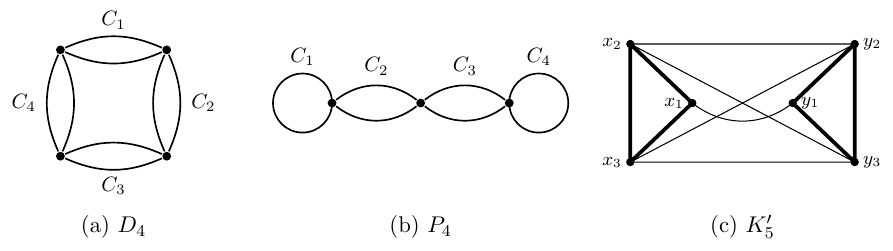}
\caption{The graphs used in the test. (a) $D_4$, where $\lk(C_1,C_3)\lk(C_2,C_4)$ odd forces a knotted cycle. (b) $P_4$, where $C_1\cup C_4$ an unlink and $\lk(C_1,C_3)\lk(C_2,C_4)\neq0$ force a nonfree handcuff graph. (c) $K_5'$, whose two disjoint triangles (thick) form a trivial link or a Hopf link in every primitive embedding. The figures show abstract graphs.}
\label{fig:patterns}
\end{figure}

Let $K_5'$ be the graph with two disjoint triangles $x_1x_2x_3$, $y_1y_2y_3$ and the five edges $x_1y_1$, $x_ky_l$ $(k,l\in\{2,3\})$; see Figure~\ref{fig:patterns}(c). Contracting $x_1y_1$ gives $K_5$. By \cite[Lemma 1.13 and Remark 1.14]{OT}, the two triangles form a trivial link or a Hopf link in every primitive embedding of $K_5'$. Call a pair of disjoint cycles $C,C'$ of $G$ \emph{rigid} if $G$ has a minor $K_5'$ obtained by deletions and by contractions of forests such that $C$ and $C'$ become the two triangles. Here no edge of $C$ or $C'$ is deleted, and the uncontracted edges of each cycle are mapped bijectively to the edges of its triangle.

\begin{lemma}\label{rigid}
In a primitive embedding every rigid pair is a trivial link or a Hopf link. In particular, if its linking number is even, then it is the unlink.
\end{lemma}

\begin{figure}[ht]
\centering
\includegraphics[width=.86\textwidth]{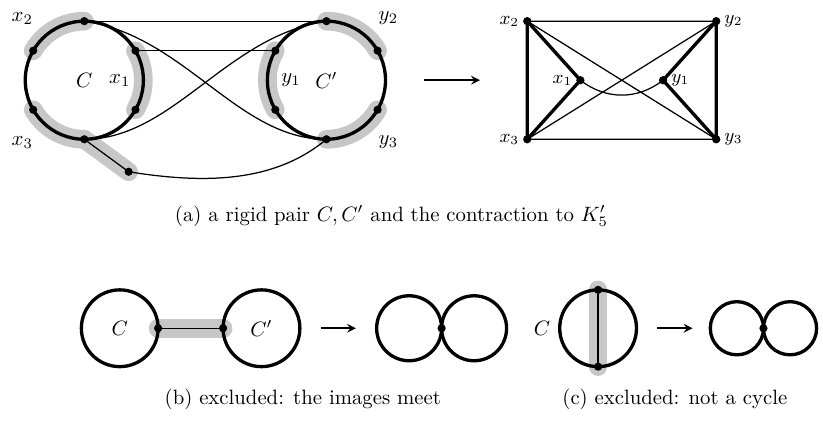}
\caption{(a) An example of a rigid pair. The shaded trees are contracted, and each meets only one of $C,C'$, in a path. (b), (c) The two situations excluded in the proof of Lemma~\ref{rigid}.}
\label{fig:rigid}
\end{figure}

\begin{proof}
Primitivity passes to spatial minors, so the induced embedding of $K_5'$ is primitive. A contracted tree meets at most one of $C$ and $C'$, since otherwise their images would intersect, and it meets that cycle in a path, possibly a vertex, or not at all, since otherwise the image of the cycle would not be a cycle; see Figure~\ref{fig:rigid}. Contracting such a tree does not change the type of the link $C\cup C'$. Hence $C\cup C'$ has the type of the link formed by the two triangles of $K_5'$.
\end{proof}

Let $\Lambda(G)$ be the set of functions $\lambda$ from the pairs of disjoint cycles of $G$ to $\FF$ that arise as linking numbers mod $2$ of embeddings of $G$. Since any two embeddings are related by isotopies and crossing changes, and only a crossing change between nonadjacent edges $e,f$ affects $\lambda$, adding $1$ exactly on the pairs with $e$ in one cycle and $f$ in the other, $\Lambda(G)$ is an affine subspace which is computed from a single diagram.

\begin{proposition}\label{test}
If $G$ is primitive, then some $\lambda\in\Lambda(G)$ satisfies the following two conditions for all cycles $C_1,\dots,C_4$ such that $C_1\cap C_3=C_2\cap C_4=\emptyset$ and $C_1\cap C_2$, $C_2\cap C_3$, $C_3\cap C_4$ are nonempty paths, possibly single vertices.
\begin{enumerate}
\item[(D)] If $C_4\cap C_1$ is also a nonempty path, then $\lambda(C_1,C_3)\lambda(C_2,C_4)=0$.
\item[(P)] If $C_1\cap C_4=\emptyset$, the pair $(C_1,C_4)$ is rigid and $\lambda(C_1,C_4)=0$, then $\lambda(C_1,C_3)\lambda(C_2,C_4)=0$.
\end{enumerate}
\end{proposition}

\begin{proof}
Let $\lambda$ come from a primitive embedding. It is knotless. If (D) failed, contracting the four paths would give $D_4$ (Figure~\ref{fig:patterns}(a)) with both opposite linking numbers odd, which contains a knotted cycle by \cite{Fo,TY}. If (P) failed, then $C_1\cup C_4$ is the unlink by Lemma~\ref{rigid}, and contracting the three paths would give a primitive embedding of $P_4$ (Figure~\ref{fig:patterns}(b)) excluded by \cite[Lemma 5]{Oz}.
\end{proof}

Condition (D) alone is the obstruction used by Miller and Naimi \cite{MN} for intrinsic knotting. After choosing a basis of the affine space, the existence of $\lambda$ is a Boolean satisfiability problem.

\section{Computations}\label{sec:comp}

For primitivity we use \cite[Theorem 1.1]{OT}. Given a diagram, we list all connected subgraphs without vertices of degree one and reduce the Wirtinger presentation of each by Tietze moves until no relator is left. Success certifies that the subgraph is free. The diagrams, the lists of graphs and the programs used here and in Section~\ref{sec:fam} are contained in the ancillary files of the arXiv version of this paper, together with a table that assigns to each part of the computations below its data, the command that checks it and the expected output. By \cite[Theorem 1.9]{OT} every 2-apex graph is primitive, and by \cite[Lemmas 2.3--2.5]{OT} vertices of degree at most two may be suppressed.

\begin{figure}[ht]
\centering
\includegraphics[width=.68\textwidth]{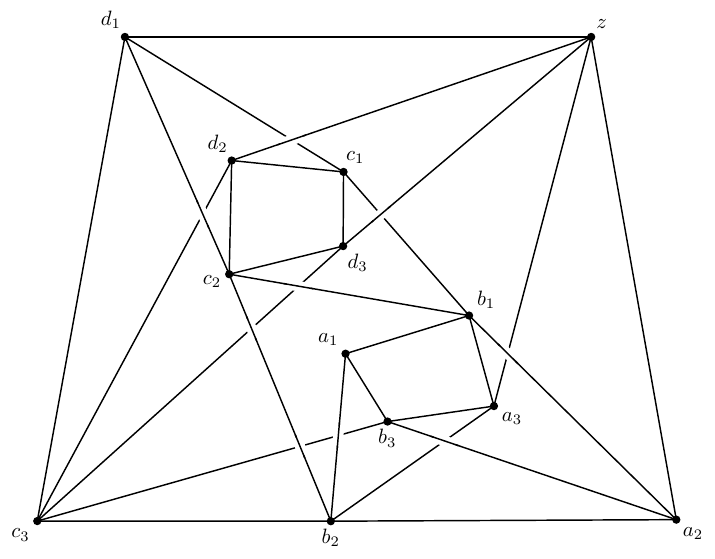}
\caption{A primitive embedding of $F-\{b_3c_1,a_1z\}$ with nine crossings.}
\label{fig:diagram}
\end{figure}

\begin{fact}\label{lattice}
Up to isomorphism and suppression of vertices of degree at most two, exactly $150$ minors of $F$, including $F$, are not 2-apex.
\begin{enumerate}[label=(\alph*)]
\item For the five graphs of Theorem~\ref{main} no $\lambda\in\Lambda(G)$ satisfies (D) and (P).
\item The five of these graphs that have size $29$, namely $F-e$ for the three types of edges and $F/e$ for $e$ not in the hexagon, contain one of the graphs in (a) as a proper minor, and so does $F$.
\item Each of the remaining $139$ graphs is a minor of one of $20$ graphs, two of size $27$ and $18$ of size $28$. Each of these $20$ graphs has a diagram, with between $9$ and 37 crossings, all of whose connected subgraphs are free. In total $459\,803\,485$ subgraphs were checked. One of the diagrams is shown in Figure~\ref{fig:diagram}.
\end{enumerate}
\end{fact}

\begin{proof}[Proof of Theorem~\ref{main}]
By (a) and Proposition~\ref{test} the five graphs are not primitive. By (c) all other minors of $F$ that are not 2-apex and contain none of the five are primitive, and the five graphs, all of size $28$, are not minors of each other. This proves minimality and completeness. The five graphs are proper minors of $F$, which is minor-minimal intrinsically knotted \cite{Fo}, so they are knotless.
\end{proof}

The test gives a second proof that $\Gop$ and $\Gad$ are not primitive. The satisfiability problems in (a) were found unsolvable by the solvers CaDiCaL, Glucose and MiniSat. For every graph for which the unsolvability of such a problem is used in this section or in Section~\ref{sec:fam}, the ancillary files contain a certificate. It lists the pairs of cycles, the linear relations between their linking numbers, the instances of (D) and (P) with a minor $K_5'$ for each rigid pair, and a proof of unsatisfiability. The $163$ certificates were checked by a separate program that does not use a solver.

\begin{fact}\label{c2}
\begin{enumerate}[label=(\alph*)]
\item The eight minor-minimal non-2-apex graphs of size at most $22$ that are knotless \cite{KM}, namely six cousins of $K_7$, one of which is the graph $N_9$ of order $9$, and two $4$-regular graphs on $11$ vertices, are primitive.
\item Up to isomorphism there are $62$ graphs of size $22$ and minimum degree at least $3$ with a one-step minor among the six cousins. Of these, $15$ have a minor in the $K_7$-family, $34$ are intrinsically knotted by condition (D), and the remaining $13$ are primitive. The class of each graph and a witness for it are listed in the ancillary files.
\end{enumerate}
\end{fact}

In (b), seven diagrams were found directly, and the other six graphs are obtained from these by $Y\Delta$-exchanges, so \cite[Theorem 1.5]{OT} applies.

\begin{proof}[Proof of Theorem~\ref{small}]
Let $G\in\Omega(\PP)$ have size at most $22$. Then $G$ is not 2-apex and has minimum degree at least $3$, so it is, or properly contains, a minor-minimal non-2-apex graph. By \cite{KM} there are $20$ such graphs of size $21$, the cousins of $K_7$, and $60$ of size $22$, and all but the eight in Computation~\ref{c2}(a) are intrinsically knotted. In the case of proper containment the smaller graph is primitive by minimality, so it is one of the six cousins, and $G$ is one of the $62$ graphs. By Computation~\ref{c2}, $G$ is intrinsically knotted in all cases, and it is minor-minimal such since $\PP\subset\KK$. Thus every knotless graph of size at most $22$ is primitive. Hence every proper minor of a member of $\Omega(\KK)$ of size at most $23$ is primitive, and that member lies in $\Omega(\PP)$. The numbers of members of $\Omega(\KK)$ are those of \cite{KM}.
\end{proof}

The count $58+34=92$ for size $22$, where $58$ is the size of the $K_{3,3,1,1}$-family including cousins, agrees with the published one.

\begin{remark}
As a numerical check of Sections~\ref{sec:op} and \ref{sec:ad}, the four cycles were constructed in $24$ random knotless diagrams of $\Gop$ and $100$ of $\Gad$, and all intersections and linking numbers agreed. Case 3a and the subcase $g\neq0$ of Case 3b did not occur in the sample. In fact they never occur. In the situation of Case 3, a computation with condition (D) shows that $M_{23}^r$ has type I, and that the index $\beta$ is the same for $M_{23}^r$, $M_{13}^r$ and $M_{13}^{s'}$. The cycle $Q$ is the difference of the cycles $z d_{\beta'} c_2b_1a_pz$ for $p=r,s'$, so $\lk(B_{\beta'2},Q)=0$ for $\beta'\ne\beta$. The cycles $B_{\beta'2}$, suitably oriented, have sum zero, so $g=0$ as well. The proof in Section~\ref{sec:ad} does not need this.
\end{remark}

For every graph in Computation~\ref{lattice} the necessary condition of Proposition~\ref{test} is also sufficient.

\begin{question}\label{suff}
Is a graph $G$ primitive whenever some $\lambda\in\Lambda(G)$ satisfies \textup{(D)} and \textup{(P)}?
\end{question}

This is the analogue for primitive embeddings of Foisy's question on condition (D) and knotless embeddings.

\begin{question}
What is the least size of a graph in $\Omega(\PP)\setminus\Omega(\KK)$? By Theorems~\ref{small} and \ref{main} it lies between $23$ and $28$.
\end{question}

\section{Families}\label{sec:fam}

The following is \cite[Lemma 3.1]{OT} for the class $\PP$, which is closed under minors, multiplication of edges, addition of loops and $Y\Delta$-exchanges.

\begin{lemma}\label{up}
Let $H$ be obtained from $G$ by a $\Delta Y$-exchange. If $H\in\Omega(\PP)$ and $G\notin\PP$, then $G\in\Omega(\PP)$.
\end{lemma}

Since $\PP$ is closed under $Y\Delta$-exchanges, a $\Delta Y$-exchange on a nonprimitive graph gives a nonprimitive graph. We call a graph \emph{terminal} if no $\Delta Y$-exchange is possible, that is, if it has no triangle. Hence, if a terminal graph obtained from a nonprimitive graph $G$ by $\Delta Y$-exchanges lies in $\Omega(\PP)$, then so does $G$, by repeated use of Lemma~\ref{up}.

\begin{figure}[ht]
\centering
\includegraphics[width=.92\textwidth]{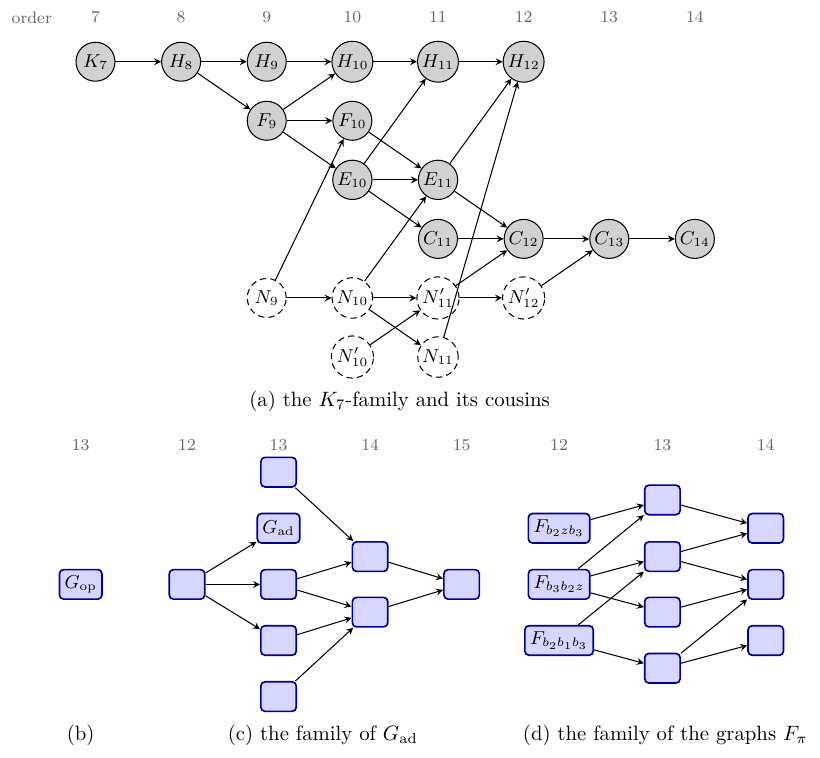}
\caption{Families under $\Delta Y$-exchanges (arrows), arranged by order. (a) The $20$ cousins of $K_7$. The $14$ shaded graphs form the $K_7$-family and lie in $\Omega(\KK)\cap\Omega(\PP)$. The six dashed ones are primitive. (b)--(d) The $20$ graphs of Theorem~\ref{cousins}, all in $\Omega(\PP)\setminus\Omega(\KK)$. The five labelled graphs are the minors of $F$.}
\label{fig:families}
\end{figure}

\begin{fact}\label{c3}
The graphs obtained from the five graphs of Theorem~\ref{main} by $\Delta Y$- and $Y\Delta$-exchanges are the $20$ graphs in Figure~\ref{fig:families}(b)--(d).
\begin{enumerate}[label=(\alph*)]
\item For none of them does some $\lambda\in\Lambda(G)$ satisfy (D) and (P).
\item Each of them has a diagram all of whose cycles are unknotted.
\item Six of them are terminal. Every graph obtained from a terminal one by deleting or contracting an edge is 2-apex or one of $28$ graphs which are primitive.
\end{enumerate}
\end{fact}

\begin{proof}[Proof of Theorem~\ref{cousins}]
By (a) and Proposition~\ref{test} the $20$ graphs are not primitive. By (c) the terminal ones lie in $\Omega(\PP)$, and by Lemma~\ref{up} so do the others. By (b) they are knotless.
\end{proof}

\begin{fact}\label{c4}
There are $1609$ graphs obtained from $G_{9,28}$ by $\Delta Y$- and $Y\Delta$-exchanges, including $G_{9,28}$.
\begin{enumerate}[label=(\alph*)]
\item All of them are obtained by $\Delta Y$-exchanges from $25$ graphs, which are intrinsically knotted by condition (D).
\item For $112$ of them, every graph obtained by deleting or contracting an edge is 2-apex or one of $406$ graphs which are primitive. Exactly $1344$ of the $1609$ graphs are among these $112$ graphs or yield one of them by $\Delta Y$-exchanges.
\item Each of the other $265$ graphs has a proper minor which is intrinsically knotted by condition (D).
\end{enumerate}
\end{fact}

The numbers $1609$ and $1344$ agree with those in \cite{MMIK}. There the minimality of some of the $1344$ graphs was assumed on the basis of Foisy's question whether condition (D) is sufficient for a knotless embedding. Computation~\ref{c4} does not use this assumption, since primitive embeddings are knotless. The $28+406=434$ graphs in Computations~\ref{c3}(c) and \ref{c4}(b) are distinct. For $295$ of them we found a diagram all of whose connected subgraphs are free, and the other $139$ are obtained from these by $Y\Delta$-exchanges. For nine graphs a random search for a diagram failed. For these at most two $\lambda\in\Lambda(G)$ satisfy (D) and (P), and a search starting from diagrams that realize such a $\lambda$ succeeded within minutes.

\begin{proof}[Proof of Theorem~\ref{count}]
The $\Delta Y$-exchange preserves intrinsic knottedness, so by (a) none of the $1609$ graphs is knotless. The $112$ graphs in (b) lie in $\Omega(\PP)$, and by Lemma~\ref{up} so do the $1344$ graphs. Since they are not knotless, they lie in $\Omega(\KK)$ by Proposition~\ref{compare}(ii). By (c) the other $265$ graphs do not lie in $\Omega(\KK)$. The $1344$ graphs have size $28$ and are not knotless, so they differ from the graphs of Theorems~\ref{small} and \ref{cousins}. This gives $14+92+3+20+1344=1473$.
\end{proof}

\begin{remark}
The other graphs listed in \cite{MMIK} have not been tested, so the number $1473$ again reflects the extent of the computation. Foisy's graph $F$ is the only member of $\Omega(\KK)$ which we know not to lie in $\Omega(\PP)$. The $434$ graphs above also support a positive answer to Question~\ref{suff}: every graph for which we searched for a primitive embedding after it had passed the test turned out to be primitive.
\end{remark}

\section{The hierarchy}\label{sec:hier}

Outerplanar, planar, linkless and knotless graphs form a hierarchy whose first three levels show the same pattern. In a talk in 2009 the author arranged the known facts in a table \cite{Hi}, in which several entries for the last level were left with question marks. Table~\ref{tab:hier} is the present state. The entries in bold are results of \cite{Oz} and of this paper.

\begin{table}[ht]
\caption{The hierarchy. Uniqueness is meant for embeddings as maps, up to ambient isotopy, unless stated otherwise. In the first two columns it refers to embeddings in the disk and in the sphere, up to homeomorphism.}
\label{tab:hier}
\centering
\small
\renewcommand{\arraystretch}{1.25}
\begin{tabular}{@{}>{\raggedright\arraybackslash}p{23mm}>{\raggedright\arraybackslash}p{24mm}>{\raggedright\arraybackslash}p{24mm}>{\raggedright\arraybackslash}p{27mm}>{\raggedright\arraybackslash}p{42mm}@{}}
\toprule
class of graphs & outerplanar & planar & linkless & knotless\\
\midrule
model embedding & in a disk, vertices on the boundary & in a sphere & flat & primitive\\
free restrictions & --- & to all subgraphs \cite{ST} & to all subgraphs \cite{RST} & to all connected subgraphs \cite{OT}\\
model exists for the whole class & yes & yes & yes \cite{RST} & \textbf{no}\\
forbidden minors & $K_4$, $K_{2,3}$ \cite{CH} & $K_5$, $K_{3,3}$ \cite{Ku} & Petersen family, $7$ graphs \cite{RST} & knotless: list of $3028$ \cite{MMIK}, partly conditional; \textbf{primitive: at least 1473; neither set contains the other; equal up to size 22}\\
Colin de Verdi\`ere invariant & $\mu\le2$ \cite{CV} & $\mu\le3$ \cite{CV} & $\mu\le4$ \cite{LS} & \textbf{primitive: independent of} $\boldsymbol{\mu\le5}$\\
model embedding unique & if $2$-connected & if $3$-connected \cite{Wh} & up to reflection, if $4$-connected \cite{RST} & \textbf{not even if $\mathbf{5}$-connected, also as images} (Proposition~\ref{ksix})\\
moves between model embeddings & $1$-switches & $2$-switches \cite{Wh} & $3$-switches \cite{RST} & open\\
\bottomrule
\end{tabular}
\end{table}

At the last level the analogy breaks for the existence of the model embedding, for the forbidden minors, for the invariant $\mu$, and for uniqueness. One reason is visible in the second row. Freeness is lost for disconnected subgraphs, so a primitive embedding may contain nontrivial links. For the same reason a triangle need not bound a disk whose interior is disjoint from the graph. The class of linkless graphs is closed under $\Delta Y$-exchanges, while $\PP$ is not (Remark~\ref{threesum}). What persists is one inclusion: every apex graph is linkless, and every 2-apex graph is primitive \cite[Theorem 1.9]{OT}. Both inclusions are proper. The graph $N_9$ is primitive but not 2-apex, and the disjoint union of two copies of $K_5$ is linkless but not apex.

Two flat embeddings of a $4$-connected graph are ambient isotopic as maps, up to reflection \cite{RST}. For primitive embeddings of $5$-connected graphs, uniqueness up to reflection was conjectured in \cite[Conjecture 1.17]{OT}. This is false, even if an embedding is regarded as its image.

The nonplanar example below uses the construction of \cite[Theorem 1.9]{OT}. In the proof given there parallel edges of the plane graph bound disks that contain no other part of the graph. We need the case without this assumption.

\begin{lemma}\label{susp}
Let $X$ be a nonempty graph embedded in a sphere $S\subset S^3$, where loops, multiple edges and isolated vertices are allowed. Place vertices $u$ and $v$ on the two sides of $S$, and join each of them to every vertex of $X$ by straight edges, that is, regard $S^3$ as the suspension of $S$ with poles $u$ and $v$. The resulting embedding is primitive.
\end{lemma}

\begin{proof}
Denote the embedded graph by $G_X$. We use induction on the number of edges of $X$ that are not loops. If $e$ is such an edge, then $G_X-e=G_{X-e}$ is primitive by induction. The graph $G_X/e$ is $G_{X/e}$ with two further edges, one at $u$ and one at $v$, each of which is parallel to an edge of $G_{X/e}$ along a disk that comes from the triangle spanned by $e$ and the pole. The interiors of these disks are disjoint from the graph. So $G_X/e$ is primitive by induction and \cite[Lemma 2.5]{OT}, and $G_X$ is primitive by \cite[Theorem 1.4]{OT}.

Suppose that all edges of $X$ are loops, and let $T$ be a spanning tree of $G_X$. It contains both edges $uy$ and $yv$ for exactly one vertex $y$ of $X$, and exactly one of the edges $ux$, $xv$ for every other vertex $x$. Identify the complement of small balls around $u$ and $v$ with $S\times[-1,1]$, where $S=S\times\{0\}$ and $u$ lies above. Let $N(x)$, for the vertices $x$ of $X$, be disjoint small disks in $S$ around the vertices such that every loop at $x$ meets $\bigcup_{x'}N(x')$ in two arcs in $N(x)$ ending at $x$. We remove from $S\times[-1,1]$ the column $N(y)\times[-1,1]$ and, for each vertex $x\neq y$ and a small $\varepsilon>0$, the column $N(x)\times[-\varepsilon,1]$ if $ux\in T$, and $N(x)\times[-1,\varepsilon]$ if $xv\in T$. What remains is a ball $B$, and its complement is a neighbourhood of $T$. Hence $G_X/T$ is obtained from the proper arcs in which $G_X$ meets $B$ by collapsing the complement of $B$ to a point, and it suffices to show that these arcs are parallel to $\partial B$ along disjoint disks.

There are two kinds of arcs. For each vertex $x\neq y$ there is a vertical arc $t_x$ over $x$, which joins the end of the column at $x$ to the bottom or to the top. For each loop $\ell$ there is the arc $\ell'\times\{0\}$, where $\ell'=\ell\setminus\operatorname{int}\bigcup_xN(x)$. The arcs $\ell'$ are pairwise disjoint, also for loops at the same vertex. Let $\ell$ be a loop at $x$. If the column at $x$ reaches the top, put $E_\ell=\ell'\times[0,1]$, and otherwise $E_\ell=\ell'\times[-1,0]$. Then $E_\ell\subset B$, and $\partial E_\ell$ consists of $\ell'\times\{0\}$ and an arc in $\partial B$, which runs along the column at $x$ and the top or the bottom. The disks $E_\ell$ are disjoint from each other and from all $t_x$.

Choose disjoint arcs $\gamma_x$, $x\neq y$, in $S\setminus\operatorname{int}\bigcup_{x'}N(x')$ from $\partial N(x)$ to $\partial N(y)$. The part of $B$ over the union of $\gamma_x$ and a radius of $N(x)$ is a disk $F_x$ whose boundary consists of $t_x$ and an arc in $\partial B$. The disks $F_x$ are disjoint from each other, but they may meet the disks $E_\ell$. Let $B'$ be the ball obtained from $B$ by removing a thin neighbourhood of $\bigcup_\ell E_\ell$. An isotopy supported near $\bigcup_\ell E_\ell$, which fixes all $t_x$, takes $B$ to $B'$. So the arcs $t_x$ are parallel to $\partial B'$ along disjoint disks. The part of $\partial B'$ in the interior of $B$ consists of a disk for each $\ell$ and contains no end point of an arc $t_x$. By an isotopy near $\partial B'$ we can therefore move the disks for the $t_x$ off this part. Then they are disjoint from all $E_\ell$ and show that the $t_x$ are parallel to $\partial B$. Together with the disks $E_\ell$ this shows that $G_X/T$ is a trivial bouquet.
\end{proof}

\begin{proposition}\label{ksix}
\begin{enumerate}[label=(\roman*)]
\item The graph of the icosahedron is $5$-connected and has infinitely many primitive embeddings whose images are pairwise inequivalent under homeomorphisms of $S^3$.
\item The nonplanar $5$-connected graph $K_7-2K_2$, obtained from $K_7$ by deleting two disjoint edges, has two primitive embeddings whose images are inequivalent under homeomorphisms of $S^3$.
\end{enumerate}
\end{proposition}

\begin{proof}
(i) The graph is planar and has two disjoint facial cycles $C_1,C_2$, so it embeds in an annulus $A$ with $\partial A=C_1\cup C_2$. By the proof of \cite[Theorem 1.18]{OT} an embedding of $A$ in $S^3$ for which $\partial A$ is the $(2,2n)$-torus link, $n\geq0$, gives a primitive embedding, and every nontrivial link formed by two disjoint cycles is a $(2,2n)$-torus link. Hence the images are inequivalent for different $n$.

(ii) The graph is obtained from the wheel $W$ with four spokes by adding adjacent vertices $u,v$ joined to all vertices of $W$. Embed $W$ in a sphere $S\subset S^3$ and add an isolated vertex $p$ in the interior of a face $f$ of $W$. Lemma~\ref{susp} for $X=W\cup\{p\}$ gives a primitive embedding. Suppressing the vertex $p$ of degree two turns the path $upv$ into an edge $uv$, which meets $S$ in one point of $f$, and preserves primitivity \cite[Lemma 2.3]{OT}. We take $f$ to be a triangle for $\varphi$ and the quadrilateral for $\varphi'$. If $f$ is a triangle and $x$ is a vertex of $W$ not on $f$, then the triangles $\partial f$ and $uvx$ have linking number $\pm1$. For $\varphi'$ no two disjoint triangles are linked: one of them does not contain the edge $uv$, and it bounds a disk, namely a face of $W$ or a cone with apex $u$ or $v$ over an edge of $W$, which is disjoint from the other triangle. Since all vertices have degree at least $5$, a homeomorphism between the images maps triangles to triangles, so there is none.
\end{proof}

Uniqueness as maps fails already for $K_6$. A primitive embedding of $K_6$ is knotless, so exactly one of the ten pairs of disjoint triangles has nonzero linking number \cite{OD}, and composition with an automorphism of $K_6$ moves this pair. In all these examples the embeddings are distinguished by linking numbers. This suggests the following form of the conjecture.

\begin{question}
Is a primitive embedding of a $5$-connected graph $G$, as a map, determined up to ambient isotopy and reflection by the absolute values of the linking numbers of the pairs of disjoint cycles of $G$ and by its restrictions to the subdivisions of $K_5$ and $K_{3,3}$ in $G$?
\end{question}

By \cite[Theorem 1.18]{OT}, a planar graph with disjoint cycles has infinitely many primitive embeddings, obtained by twisting an annulus that contains the graph. Any set of moves which plays the role of the $3$-switches must therefore include such twists.

\begin{question}
Is there a finite list of types of moves, supported near spheres that meet the graph in at most four points or near annuli, which relates any two primitive embeddings of a graph?
\end{question}

\section*{Disclosure}
The author used Anthropic's Claude to find the graphs, develop the proofs, write the programs and draft the manuscript. OpenAI's ChatGPT was also used to review the manuscript, independently verify several enumerations and suggest improvements to the proofs.

\end{document}